\documentclass[a4paper,UKenglish,cleveref,autoref,numberwithinsect]{lipics-v2021}
\pdfoutput=1
\nolinenumbers
\hideLIPIcs
\AtBeginDocument{\hypersetup{pdfsubject={}}}

\usepackage{mathtools}
\usepackage{tikz}
\usepackage{tikz-cd}
\usetikzlibrary{arrows.meta}
\usepackage{booktabs}

\DeclareUnicodeCharacter{03C3}{\ensuremath{\sigma}}
\DeclareUnicodeCharacter{03C7}{\ensuremath{\chi}}
\DeclareUnicodeCharacter{03C8}{\ensuremath{\psi}}
\DeclareUnicodeCharacter{03C0}{\ensuremath{\pi}}
\DeclareUnicodeCharacter{03B7}{\ensuremath{\eta}}
\DeclareUnicodeCharacter{039E}{\ensuremath{\Xi}}
\DeclareUnicodeCharacter{2261}{\ensuremath{\equiv}}
\DeclareUnicodeCharacter{2245}{\ensuremath{\cong}}
\DeclareUnicodeCharacter{2190}{\ensuremath{\leftarrow}}
\DeclareUnicodeCharacter{21A6}{\ensuremath{\mapsto}}
\DeclareUnicodeCharacter{2124}{\ensuremath{\mathbb{Z}}}
\DeclareUnicodeCharacter{2081}{\ensuremath{{}_1}}
\DeclareUnicodeCharacter{2083}{\ensuremath{{}_3}}
\DeclareUnicodeCharacter{2084}{\ensuremath{{}_4}}
\DeclareUnicodeCharacter{207B}{\ensuremath{{}^{-}}}
\DeclareUnicodeCharacter{00B9}{\ensuremath{{}^1}}
\DeclareUnicodeCharacter{00B3}{\ensuremath{{}^3}}
\DeclareUnicodeCharacter{00B7}{\ensuremath{\cdot}}
\DeclareUnicodeCharacter{2219}{\ensuremath{\bullet}}
\DeclareUnicodeCharacter{03A9}{\ensuremath{\Omega}}
\DeclareUnicodeCharacter{03BA}{\ensuremath{\kappa}}
\DeclareUnicodeCharacter{03BC}{\ensuremath{\mu}}
\DeclareUnicodeCharacter{03A0}{\ensuremath{\Pi}}
\DeclareUnicodeCharacter{2323}{\ensuremath{\smile}}

\newcommand{\Sn}[1]{\mathbb{S}^{#1}}
\newcommand{\ZZ}{\mathbb{Z}}
\newcommand{\T}{\mathbb{T}}
\newcommand{\ptdto}{\to_{\ast}}
\newcommand{\north}{\mathsf{N}}
\newcommand{\south}{\mathsf{S}}
\newcommand{\merid}{\mathsf{merid}}
\newcommand{\base}{\mathsf{base}}
\newcommand{\lloop}{\mathsf{loop}}

\newcommand{\refl}{\mathsf{refl}}
\newcommand{\inl}{\mathsf{inl}}
\newcommand{\inr}{\mathsf{inr}}
\newcommand{\glue}{\mathsf{glue}}

\newcommand{\id}{\mathrm{id}}
\newcommand{\ua}{\mathsf{ua}}
\newcommand{\trp}{\mathsf{trp}}
\newcommand{\ap}[1]{[#1]}
\newcommand{\settrunc}[1]{\lvert #1\rvert_0}
\newcommand{\J}{\mathsf{J}}
\newcommand{\nil}{[\,]}
\newcommand{\cons}{\mathbin{::}}
\newcommand{\concat}{\mathbin{+\!\!+}}
\newcommand{\unit}{\mathsf{unit}}
\newcommand{\Code}{\mathsf{Code}}
\newcommand{\enc}{\mathsf{enc}}
\newcommand{\K}[1]{K(\ZZ,#1)}
\newcommand{\cupp}{\smile}
\newcommand{\HI}{\mathsf{HI}}
\newcommand{\Area}{\mathrm{Area}}
\newcommand{\agda}[1]{\texttt{#1}}

\title{The James--Hopf Invariant in Univalent Foundations}
\subtitle{Or How Brunerie's Number Is \texorpdfstring{--2}{−2}, Yet Again}
\titlerunning{The James--Hopf Invariant in Univalent Foundations}

\author{Pierre Cagne}{Department of Computer Science, Appalachian State
  University, Boone, NC, USA}{cagnep@appstate.edu}{https://orcid.org/0000-0003-3990-726X}{}

\authorrunning{P. Cagne}

\Copyright{Pierre Cagne}



\supplementdetails[subcategory={Formalization},
  linktext={https://github.com/pierrecagne/\\james-hopf-agda}]{Software}{https://github.com/pierrecagne/james-hopf-agda}

\acknowledgements{The Agda formalization was written by Claude Opus~5.5,
  a generative AI model by Anthropic, used through Claude Code, under the
  author's direction. The author reviewed every module and checked that
  its definitions and statements match those of the paper. The author also
  used Claude Opus~5.5 to draft parts of the text, to prepare the
  bibliography and to revise the paper in interactive editing sessions.
  For the code as for the text, the author kept full editorial control.
  The author decided the mathematical content and the structure of both,
  examined every proposed change in detail before accepting it, and edited
  or rejected those that were inaccurate, imprecise or unclear. The author
  checked every bibliography entry against its source and takes full
  responsibility for the content.}

\EventEditors{John Q. Open and Joan R. Access}
\EventNoEds{2}
\EventLongTitle{42nd Conference on Very Important Topics (CVIT 2016)}
\EventShortTitle{CVIT 2016}
\EventAcronym{CVIT}
\EventYear{2016}
\EventDate{December 24--27, 2016}
\EventLocation{Little Whinging, United Kingdom}
\EventLogo{}
\SeriesVolume{42}
\ArticleNo{23}

\begin{document}

\maketitle

\begin{abstract}
  Brunerie's number is the integer $n$ such that
  $\pi_4(\Sn 3)\cong\ZZ/n\ZZ$. In homotopy type theory it is defined, up to
  sign, as the image under an isomorphism $\pi_3(\Sn 2)\cong\ZZ$ of the
  Whitehead product $[i_2,i_2]\in\pi_3(\Sn 2)$, where $i_2\in\pi_2(\Sn 2)$ is the class of
  the identity map of $\Sn 2$. We give a new proof that $n=\pm2$, based on the
  James--Hopf map $H:\J(\Sn 1)\to\J(\Sn 2)$ between James constructions,
  which model the loop spaces $\Omega\Sn 2$ and $\Omega\Sn 3$.
  We use the abelianized form of $H$, which sends a word $[x_1,\dots,x_k]$ of
  points of $\Sn 1$ to $\sum_{i<j}x_i\cupp x_j\in\K 2$. We apply it to a representative of $[i_2,i_2]$
  given by a commutator of two loops in $\Omega\Sn 2$. This commutator is a
  word of four letters, and the six terms of the sum add up to $-2$. By
  contrast, the word obtained from the Hopf map $\Sn 3\to\Sn 2$, the
  projection of the Hopf fibration, has three letters, and the three terms of its sum add up to $1$.
  These counts are the values at $[i_2,i_2]$ and at the Hopf map of a
  group homomorphism $\pi_3(\Sn 2)\to\ZZ$ induced by the James--Hopf map.
  Since the latter is $1$, this homomorphism is an isomorphism, so
  $n=\pm2$ and $\pi_4(\Sn 3)\cong\ZZ/2\ZZ$. Unlike Brunerie's original proof, ours uses
  neither cohomology rings nor the Gysin sequence, and unlike Ljungstr\"om and
  M\"ortberg's direct proof, it needs no lift through the Hopf fibration. The
  proof is formalized in Cubical Agda.
\end{abstract}

\section{Introduction}

In his thesis~\cite{Brunerie2016}, Brunerie proved in homotopy type theory
that $\pi_4(\Sn 3)\cong\ZZ/n\ZZ$ for an explicitly defined integer $n$. This integer is now called Brunerie's number. Let
$i_2\in\pi_2(\Sn 2)$ be the class of the identity map of $\Sn 2$. Then $n$ is
the image of the Whitehead product $[i_2,i_2]\in\pi_3(\Sn 2)$ under a group
isomorphism $\pi_3(\Sn 2)\cong\ZZ$. It is defined only up to sign, because the
isomorphism is not unique. Since every construction involved is constructive,
Brunerie conjectured that a computational interpretation of univalence would
compute $n$ by normalization. The second half of his thesis proves $|n|=2$ by
hand. That proof develops a synthetic theory of cohomology, the Hopf invariant
defined with the cup product in a cofibre, and the Gysin sequence.

Normalizing Brunerie's original definition of $n$ has turned out to be out of
reach. Ljungstr\"om and M\"ortberg~\cite{LM2023} formalized Brunerie's proof in
Cubical Agda~\cite{VMA2019}, and they gave a second, more direct proof. It
follows a representative of $[i_2,i_2]$ through the Hopf fibration and through
a sequence of explicit simplifications. The last element of that sequence
normalizes to $-2$ in a few seconds.

In this paper we give a third proof that $|n|=2$. Its main tool is the
\emph{James--Hopf map}. James~\cite{James1955} showed that for a connected space $X$, the
loop space $\Omega\Sigma X$ is equivalent to the reduced product $\J(X)$, the
free monoid on the points of $X$ in which the base point is the
unit. In a subsequent paper~\cite{James1957}, he defined combinatorial maps out
of $\J(X)$ that generalize Hopf's invariant. Among them is the James--Hopf
map
\[
  H:\J(X)\to\J(X\wedge X),\qquad
  [x_1,\dots,x_k]\mapsto\prod_{i<j}[x_i\wedge x_j],
\]
with the pairs taken in lexicographic order. Here $X\wedge X$ is the smash
product, the cofibre of the inclusion $X\vee X\to X\times X$, and
$x\wedge y$ is the image of $(x,y)$. Since $x\wedge x_0$ and $x_0\wedge y$ are
the base point, $H$ is compatible with the unit of $\J(X)$. In homotopy type
theory, the
James construction and the equivalence $\Omega\Sigma X\simeq\J(X)$ are due to
Brunerie~\cite{Brunerie2016}, who later formalized them in
Agda~\cite{Brunerie2019}. An
independent formalization by Kang is part of the cubical library~\cite{cubical}. The
map $H$ is defined by recursion on words, so it is
a short definition in this setting. The work lies in evaluating it on a
representative of $[i_2,i_2]$ of the right form.

The representative comes from~\cite[\S6]{CBKB2024}. There, the Whitehead product
$[\alpha,\beta]$ of two maps out of suspensions is shown to be homotopic to a
map out of a join whose action on the generating cell is a conjugate of a
commutator. For $\alpha=\beta=\id_{\Sn 2}$, this is the map
$\Sn 1*\Sn 1\to\Sn 2$ that sends $\glue(a,b)$ to
\[
  c(a,b)\coloneqq\sigma(b)^{-1}\cdot\sigma(a)\cdot\sigma(b)\cdot\sigma(a)^{-1},
\]
where $\sigma:\Sn 1\to\Omega\Sn 2$ is the suspension map. Under
$\Omega\Sn 2\simeq\J(\Sn 1)$ the loop $c(a,b)$ becomes the word
$[b^{-1},a,b,a^{-1}]$. Here $a$ and $b$ range over the circle, so $c$ is a
family of loops indexed by the torus $\T^2=\Sn 1\times\Sn 1$, and $c(a,b)$ is
trivial when $a$ or $b$ is the base point. We call a family of loops
$\T^2\to\Omega\Sn 2$ with this property a \emph{normalized torus}. We use the
abelianized form $h$ of $H$, which sends a word $[x_1,\dots,x_k]$ to
$\sum_{i<j}x_i\cupp x_j\in\K 2$, and the map $\chi:(\T^2\to\K 2)\to\ZZ$ that
sends a map to its class in $H^2(\T^2)\cong\ZZ$. We construct a map
$\HI:(\Sn 1*\Sn 1\ptdto\Sn 2)\to\ZZ$, which plays the role of Hopf's invariant,
and for which the following square commutes:
\[
  \begin{tikzcd}[column sep=large]
    \text{normalized tori} \ar[r,"\enc\circ-"] \ar[d,"t\mapsto\bar t"']
      & (\T^2\to\J(\Sn 1)) \ar[r,"h\circ-"]
      & (\T^2\to\K 2) \ar[d,"\chi"] \\
    (\Sn 1*\Sn 1\ptdto\Sn 2) \ar[rr,"\HI"']
      & & \ZZ
  \end{tikzcd}
\]
The left map sends $t$ to the map $\bar t:\Sn 1*\Sn 1\to\Sn 2$ that sends
$\glue(a,b)$ to $t(a,b)$. For $c$, the top path gives a sum of six integers, each
of which is $0$ or $\pm1$, and they add up to $-2$. For a normalized torus that
represents the Hopf map, the top path gives a sum of three terms, equal to $1$.
The map $\HI$ induces a group homomorphism $\settrunc{\HI}:\pi_3(\Sn 2)\to\ZZ$ on
homotopy classes, and the class of $\bar c$ is $[i_2,i_2]$. Hence
$\settrunc{\HI}$ is an isomorphism, and it sends $[i_2,i_2]$ to $-2$.

\begin{figure}
\centering
\begin{tikzpicture}[scale=1.7,>={Stealth[length=3pt,width=2.5pt]},
    letter/.style={thick,->}]
  \draw[gray!35] (-1.4,-1.4) grid (1.4,0.6);
  \draw[->,gray] (-1.5,0)--(1.6,0) node[right]{\small $a$};
  \draw[->,gray] (0,-1.5)--(0,0.7) node[above]{\small $b$};
  \fill[blue!12] (0,0)--(0,-1)--(1,-1)--(1,0)--cycle;
  \fill[red!12] (0,0)--(0,-1)--(-1,0)--cycle;
  \draw[letter,red!50!blue] (0,0)--(0,-1) node[midway,right]{\small $b^{-1}$};
  \draw[letter,blue] (0,-1)--(1,-1) node[midway,below]{\small $a$};
  \draw[letter,blue] (1,-1)--(1,0) node[midway,right]{\small $b$};
  \draw[letter,blue] (1,0)--(0,0) node[midway,above]{\small $a^{-1}$};
  \node[blue] at (0.62,-0.72) {\small $+1$};
  \draw[letter,red] (0,-1)--(-1,0) node[midway,below left]{\small $a^{-1}b$};
  \draw[letter,red] (-1,0)--(0,0) node[midway,above]{\small $a$};
  \node[red] at (-0.33,-0.3) {\small $-\tfrac12$};
\end{tikzpicture}
\caption{The word $[b^{-1},a,b,a^{-1}]$ of $c$ (blue) and the word
  $[b^{-1},a^{-1}b,a]$ of the Hopf map (red), as lattice
  paths. The numbers are signed areas. The value of
  $\HI$ is $-2$ times the area: $-2$ for $c$, $1$ for the Hopf map.}
\label{fig:lattice}
\end{figure}
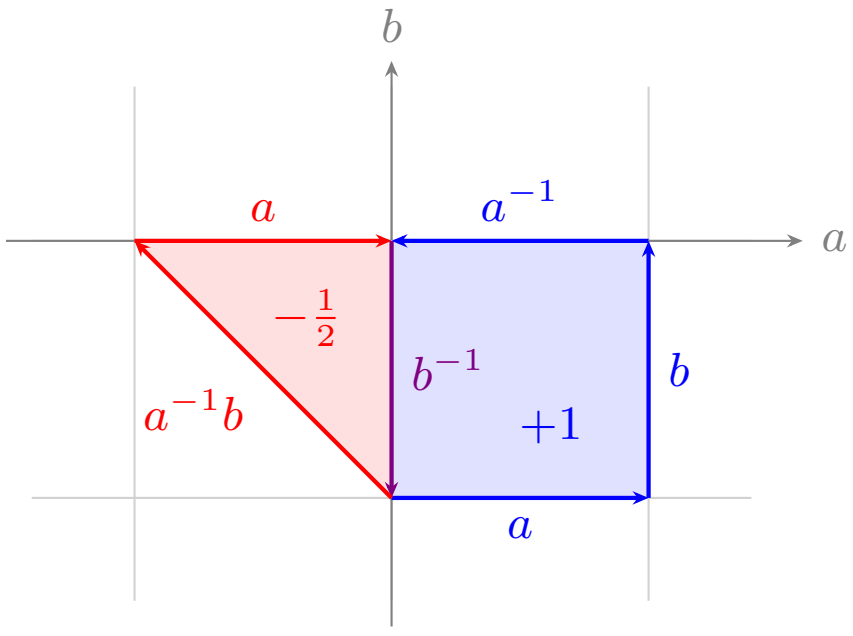

\Cref{fig:lattice} pictures this count. Read a letter $a^pb^q$ as the step
$(p,q)$ in $\ZZ^2$. A word is then a lattice path. We show in
\cref{thm:area} that the count attached to a word is minus twice the signed
area that the path encloses. The word of $c$
goes once counterclockwise around a unit square. The word of the Hopf map goes
clockwise around half of it. The factor $2$ is the ratio between the two
areas.

\paragraph*{Contributions}
\begin{itemize}
\item For pointed types $X$ and $Y$ and a map $\mu:X\times X\to Y$ that
  collapses both axes, we define the James--Hopf map
  $H_\mu:\J(X)\to\J(Y)$. For $Y=X\wedge X$ and $\mu$ the quotient map, it
  is James's map. For $X=\Sn 1$, we define its abelianization
  $h:\J(\Sn 1)\to\K 2$ and compute $h$ on words (\cref{sec:james-hopf}).
\item We show that the equivalence $\Omega\Sigma X\simeq\J(X)$ sends
  composition of loops to concatenation of words and $\sigma(x)$ to the
  one-letter word $[x]$ (\cref{sec:james-hopf}).
\item We build from $h$ a map
  $\HI:(\Sn 1*\Sn 1\ptdto\Sn 2)\to\ZZ$. We compute it on the commutator representative of
  $[i_2,i_2]$ and on the Hopf map, with values $-2$ and $1$, by counting pairs
  (\cref{sec:counting}).
\item We deduce that the induced map $\settrunc{\HI}:\pi_3(\Sn 2)\to\ZZ$ is a group
  isomorphism, that every isomorphism
  $\pi_3(\Sn 2)\cong\ZZ$ sends $[i_2,i_2]$ to $\pm2$, and that
  $\pi_4(\Sn 3)\cong\ZZ/2\ZZ$ (\cref{sec:brunerie}).
\end{itemize}
All of these results are formalized in Cubical Agda, without postulates
(\cref{sec:conclusion}).

Like every proof of $|n|=2$ that we know of, ours uses the isomorphism
$\pi_3(\Sn 2)\cong\ZZ$ obtained from the Hopf fibration. The computation of $n$
takes place entirely in $\pi_3(\Sn 2)$. We can then conclude
$\pi_4(\Sn 3)\cong\ZZ/2\ZZ$ by following
Brunerie~\cite[Cor.~3.4.5]{Brunerie2016}. Our proof does not
compute any cohomology ring and does not use the Gysin sequence. The only
cohomology groups involved are $H^2(\T^2)\cong\ZZ$ and $H^2(\Sn 1)=0$,
together with the cup product of two classes of degree one, of which we use
only bilinearity. In particular, we do not use graded commutativity.
Ljungstr\"om and M\"ortberg's direct proof~\cite{LM2023} also avoids cohomology
rings and the Gysin sequence. Compared with it, we replace the lift through the
Hopf fibration and the laws of the multiplication $\Sn 1\times\Sn 1\to\Sn 2$ by
the James construction, these two cohomology groups and the bilinearity of the
cup product.

\paragraph*{Related Work}
Brunerie's proof of $|n|=2$ occupies the second half of his
thesis~\cite{Brunerie2016}. Ljungstr\"om and M\"ortberg~\cite{LM2023,LM2024}
formalized it, and gave a new proof by explicit lifts through the Hopf
fibration. We replace these lifts by the James--Hopf map and share the last
stage of their formalized computation (\cref{sec:conclusion}). Synthetic cohomology in Cubical Agda, including the cup product on
Eilenberg--MacLane spaces and the computation of $H^2(\T^2)$, is developed by
Brunerie, Ljungstr\"om and M\"ortberg~\cite{BLM2022}. The James construction in
homotopy type theory is due to Brunerie~\cite{Brunerie2019}. In his thesis, it
is used for the other half of the theorem: it yields
$\pi_4(\Sn 3)\cong\pi_3(\Sn 2)/\langle[i_2,i_2]\rangle$. The commutator form of the Whitehead product, and the
identification of the connecting maps in the long exact sequence of the
evaluation fibration with Whitehead products, are due to Cagne, Buchholtz, Kraus and
Bezem~\cite{CBKB2024}.

To our knowledge, the James--Hopf map has not been defined in homotopy type
theory before. In an extended abstract, Jack~\cite{Jack2023} reports work in
progress on another Brunerie number in cubical type theory. It goes through
$\pi_2$ of the James construction on $\Sn 1$ and a map from the third stage of
its word-length filtration to $\Sn 2$, which plays the role of our $h$ on words
of length at most~$3$. That map is defined on cells, and on two-letter words it
is the map $\mu$ of \cref{sec:james-hopf}, up to the order of the letters. The
abstract does not relate it to the James--Hopf map, and it obtains the value by
normalization.

Devalapurkar and Haine~\cite{DH2021} construct Hopf maps
$\Omega\Sigma X\to\Omega\Sigma(X^{\wedge k})$, where
$X^{\wedge k}=X\wedge\dots\wedge X$ is the $k$-fold smash power, from the
James splitting in any $\infty$-topos. The case $k=2$ corresponds to the
James--Hopf map. They use these maps to prove the metastable EHP
sequence. Their argument should therefore be valid in homotopy
type theory. However, the case $X=\Sn 1$ and $\pi_3$ that we need lies outside
the metastable range.
The stable James splitting
$\Sigma\Omega\Sigma X\simeq\Sigma X\vee\Sigma(X\wedge\Omega\Sigma X)$ and
their Hilton--Milnor splitting have been formalized in the cubical
library by Huang~\cite{cubical}, but neither the Hopf maps nor the EHP
sequence.
In classical homotopy theory, the description of James--Hopf maps on
words goes back to James~\cite{James1957}; see Grbi\'c and Wu~\cite{GrbicWu2006} for a
combinatorial treatment.

\paragraph*{Conventions}
We work in homotopy type theory~\cite{HoTTBook}. Paths compose from
right to left, as in Cagne et al.~\cite{CBKB2024}: for $p:x=y$ and $q:y=z$ we write
$q\cdot p:x=z$, which is ``first $p$, then $q$''. We write $p^{-1}$ for the
inverse of $p$, $\refl$ for reflexivity, and $\ap f(p):f(x)=f(y)$ for the
action of a function $f$ on a path $p:x=y$. For a type family
$P:A\to\mathcal U$ over a universe $\mathcal U$ and a path $p:x=y$ in $A$, we
write $\trp^P(p,{-}):P(x)\to P(y)$ for transport along $p$. We assume
the univalence axiom, and write $\ua:(A\simeq B)\to(A=B)$ for the inverse of
the canonical map $(A=B)\to(A\simeq B)$. Thus transport along $\ua(e)$ in the
family $\id_{\mathcal U}$ identifies with the underlying map of $e$.

A pointed type is a type $X$ together with a point $x_0:X$. The type
$A\ptdto X$ of pointed maps between two pointed types $A$ and $X$ is the type
of maps $f$ with a pointing path $f_0:f(a_0)=x_0$. The loop space $\Omega X$ is pointed at $\refl$. The
suspension $\Sigma A$ of a type $A$ has points $\north$ and $\south$, and paths
$\merid(a):\north=\south$ for $a:A$. For a pointed type $A$, the suspension map is
\[
  \sigma:A\to\Omega\Sigma A,\qquad \sigma(a)\coloneqq\merid(a_0)^{-1}\cdot\merid(a),
\]
and the inverse law gives a path $\sigma(a_0)=\refl$.

The circle $\Sn 1$ has a point $\base$ and a loop $\lloop$. It is an H-space:
we write $x\cdot y$ for its multiplication, which has unit $\base$, and
$x^{-1}$ for its inversion, which reverses $\lloop$. We use $\Sn 2\coloneqq\Sigma\Sn 1$, pointed at
$\north$. The join $A*B$ of two types $A$ and $B$ has points $\inl(a)$
and $\inr(b)$, for $a:A$ and $b:B$, and paths $\glue(a,b):\inl(a)=\inr(b)$. When $A$ is pointed, $A*B$ is pointed at
$\inl(a_0)$.

For $n\ge1$, $\pi_n(X)\coloneqq\settrunc{\Sn n\ptdto X}$ is the $n$-th
homotopy group. Following Ljungstr\"om and M\"ortberg~\cite{LM2023}, we also use
$\pi_3^*(X)\coloneqq\settrunc{\Sn 1*\Sn 1\ptdto X}$. It carries a group
structure for which the equivalence $\Sn 3\simeq\Sn 1*\Sn 1$ induces a group
isomorphism $\pi_3(X)\cong\pi_3^*(X)$.

We use the Eilenberg--MacLane spaces of Brunerie, Ljungstr\"om and
M\"ortberg~\cite{BLM2022}: $\K n\coloneqq\lvert\Sn n\rvert_n$ for $n\ge1$,
with the truncation map $\lvert-\rvert:\Sn n\to\K n$.
Since $\K n\simeq\Omega\K{n+1}$, each $\K n$ is an H-space: it carries an
addition $+:\K n\times\K n\to\K n$, with unit $0$ and inverse $-$, whose
laws hold up to paths. These operations, and the cup product
$\cupp:\K n\times\K m\to\K{n+m}$, are given explicitly there. We write $H^n(A)\coloneqq\settrunc{A\to\K n}$; pointwise addition
makes it an abelian group.

Since $\Sn 1$ is a 1-type, the truncation map $\lvert-\rvert:\Sn 1\to\K 1$ is
an equivalence, and we work transparently over it: for $x,y:\Sn 1$, we write
$x\cupp y$ for $\lvert x\rvert\cupp\lvert y\rvert$. This is the only case
of the cup product that we use. It is defined by circle induction on $x$: for
$y:\Sn 1$,
\[
  \base\cupp y\coloneqq0,\qquad
  \ap{{-}\cupp y}(\lloop)\coloneqq\ap{\lvert-\rvert}(\sigma(y)).
\]

We write $\T^2\coloneqq\Sn 1\times\Sn 1$, and we identify transparently a map
$\T^2\to Y$ with its curried form $\Sn 1\to\Sn 1\to Y$, writing $t(a,b)$ for
$t(a)(b)$.

\section{The James--Hopf Map}
\label{sec:james-hopf}

\subsection{The James Construction}

\begin{definition}[{\cite{Brunerie2016,Brunerie2019}}]
  Let $X$ be a pointed type. The \emph{James construction} $\J(X)$ is the
  higher inductive type with constructors
  \[
    \nil:\J(X),\qquad
    {\cons}:X\to\J(X)\to\J(X),\qquad
    \unit:\textstyle\prod_{w:\J(X)}w=x_0\cons w.
  \]
\end{definition}

We write $[x_1,\dots,x_k]$ for $x_1\cons\dots\cons x_k\cons\nil$. Concatenation
$u\concat w$ is defined by recursion on $u$:
\[
  \nil\concat w\coloneqq w,\qquad
  (x\cons u)\concat w\coloneqq x\cons(u\concat w),\qquad
  \ap{{-}\concat w}(\unit_u)\coloneqq\unit_{u\concat w}.
\]
A pointed map $f:X\ptdto Y$ acts letter by letter. It gives a map $\J(f):\J(X)\to\J(Y)$ defined by
\begin{gather*}
  \J(f)(\nil)\coloneqq\nil,\qquad
  \J(f)(x\cons w)\coloneqq f(x)\cons\J(f)(w),\\
  \ap{\J(f)}(\unit_w)\coloneqq\ap{{-}\cons\J(f)(w)}(f_0)^{-1}\cdot\unit_{\J(f)(w)}.
\end{gather*}

\begin{theorem}[{\cite{Brunerie2016,Brunerie2019}}]\label{thm:james}
  If $X$ is a connected pointed type, then $\Omega\Sigma X\simeq\J(X)$.
\end{theorem}

We recall the map $\Omega\Sigma X\to\J(X)$. The map $x_0\cons{-}$ is
homotopic to the identity through $\unit$, hence it is an equivalence. Being
an equivalence is a proposition and $X$ is connected, so every
$x\cons{-}:\J(X)\to\J(X)$ is an equivalence. Define
$\Code:\Sigma X\to\mathcal U$ by
\[
  \Code(\north)\coloneqq\J(X),\qquad
  \Code(\south)\coloneqq\J(X),\qquad
  \ap{\Code}(\merid(x))\coloneqq\ua(x\cons{-}),
\]
and let $\enc(p)\coloneqq\trp^{\Code}(p,\nil)$ for $p:\Omega\Sigma X$.
This $\enc$ is the equivalence of \cref{thm:james}.

\begin{lemma}\label{lem:enc}
  Let $X$ be a connected pointed type. For all $p,q:\Omega\Sigma X$ and $x:X$,
  \begin{enumerate}
  \item $\enc(\refl)=\nil$;
  \item $\enc(q\cdot p)=\enc(q)\concat\enc(p)$;
  \item $\enc(\sigma(x))=[x]$.
  \end{enumerate}
\end{lemma}

\begin{proof}
  The first item is immediate. For the second, fix $w:\J(X)$. We first extend
  the map ${-}\concat w$ on $\Code(\north)$ and $\Code(\south)$ to a family
  $F_w:\prod_{y:\Sigma X}\Code(y)\to\Code(y)$. Over $\merid(x)$, we need a
  dependent path over $\ua(x\cons{-})$. It amounts to the commutation of
  ${-}\concat w$ with $x\cons{-}$, which holds by definition:
  $(x\cons u)\concat w\equiv x\cons(u\concat w)$. Then, for $y:\Sigma X$ and
  $q:\north=y$,
  \[
    \trp^{\Code}(q,w)=F_w\bigl(\trp^{\Code}(q,\nil)\bigr),
  \]
  by path induction on $q$: at $q\equiv\refl$, both sides are $w$, because
  $\nil\concat w\equiv w$. At $y\equiv\north$ this reads
  $\trp^{\Code}(q,w)=\enc(q)\concat w$. Hence
  \[
    \enc(q\cdot p)
    =\trp^{\Code}(q,\trp^{\Code}(p,\nil))
    =\trp^{\Code}(q,\enc(p))
    =\enc(q)\concat\enc(p).
  \]
  For the third item, transport along $\merid(x)$ identifies with
  $x\cons{-}$, and transport along $\merid(x_0)^{-1}$ with the inverse of
  $x_0\cons{-}$. The latter is homotopic to the identity, since
  $x_0\cons{-}$ is, through $\unit$. Hence transport along $\sigma(x)$
  identifies with $x\cons{-}$, and $\enc(\sigma(x))=[x]$.
\end{proof}

With right-to-left composition, the order of the factors of a loop is the
order of the letters of its word: $\enc(\sigma(x_1)\cdot\ldots\cdot\sigma(x_k))=[x_1,\dots,x_k]$.
The path itself traverses $\sigma(x_k)$ first.

For the circle we also need the word of an inverse. As a monoid $\J(\Sn 1)$
has no inverses, but $\Sn 1$ does.

\begin{lemma}\label{lem:inv-sigma}
  For $x:\Sn 1$, we have $\sigma(x)^{-1}=\sigma(x^{-1})$ in $\Omega\Sn 2$.
  Hence $\enc(\sigma(x)^{-1})=[x^{-1}]$.
\end{lemma}

\begin{proof}
  We first show a property of loops in an arbitrary type. Let $\ell$ be a
  loop with a path $s:\ell=\refl$, and let
  $e_s\coloneqq s^{-1}\cdot\ap{(-)^{-1}}(s):\ell^{-1}=\ell$. Then, for every
  $\theta:\ell=\ell$,
  \[
    \theta^{-1}\cdot e_s=e_s\cdot\ap{(-)^{-1}}(\theta).
  \]
  By path induction on $s$, we may assume $\ell\equiv\refl$ and
  $s\equiv\refl$. Then $e_s$ is $\refl$, and the equation becomes
  $\ap{(-)^{-1}}(\theta)=\theta^{-1}$, which holds for every 2-loop $\theta$.

  We now apply this with $\ell\coloneqq\sigma(\base)$, with $s$ the path
  $\sigma(\base)=\refl$ given by the inverse law, and with
  $\theta\coloneqq\ap\sigma(\lloop)$. We prove
  $\sigma(x)^{-1}=\sigma(x^{-1})$ by circle induction on $x$. At $\base$,
  we use $e_s:\sigma(\base)^{-1}=\sigma(\base)$, since
  $\base^{-1}\equiv\base$. Over $\lloop$, the two sides act by
  $\ap{(-)^{-1}}(\theta)$ and by $\ap\sigma(\lloop^{-1})=\theta^{-1}$, so we
  need the square $\theta^{-1}\cdot e_s=e_s\cdot\ap{(-)^{-1}}(\theta)$. This
  is the property above. The second claim follows from \cref{lem:enc}.
\end{proof}

The first claim of \cref{lem:inv-sigma} is also in the cubical
library~\cite{cubical}, as \agda{σ-invSphere}.

\begin{corollary}\label{cor:enc-word}
  For $x_1,\dots,x_k:\Sn 1$ and $\epsilon_1,\dots,\epsilon_k\in\{1,-1\}$,
  \[
    \enc\bigl(\sigma(x_1)^{\epsilon_1}\cdot\ldots\cdot\sigma(x_k)^{\epsilon_k}\bigr)
    =[x_1^{\epsilon_1},\dots,x_k^{\epsilon_k}].
  \]
\end{corollary}

\subsection{Definition of the Map}
\label{sec:james-hopf-def}

Let $X$ and $Y$ be pointed types, and let $\mu:X\times X\to Y$ be a map that
collapses both axes, i.e., that comes with paths $\mu(x,x_0)=y_0$ and
$\mu(x_0,x')=y_0$ for $x,x':X$, and the two paths agree at $(x_0,x_0)$. For
$x:X$, the first path makes $\mu_x\coloneqq\mu(x,{-})$ a pointed map
$X\ptdto Y$, so $\J(\mu_x):\J(X)\to\J(Y)$ applies $\mu_x$ to every letter.

\begin{definition}\label{def:H}
  The \emph{James--Hopf map} of $\mu$ is the map $H_\mu:\J(X)\to\J(Y)$
  defined by
  \[
    H_\mu(\nil)\coloneqq\nil,\qquad
    H_\mu(x\cons w)\coloneqq\J(\mu_x)(w)\concat H_\mu(w),\qquad
    \ap{H_\mu}(\unit_w)\coloneqq\ap{{-}\concat H_\mu(w)}(\kappa_w),
  \]
  where $\kappa_w:\nil=\J(\mu_{x_0})(w)$ is defined by induction on $w$.
  Every letter $\mu(x_0,x')$ of $\J(\mu_{x_0})(w)$ is equal to $y_0$ by the
  second path, and $\kappa$ removes these letters one by one with $\unit$.
  The $\unit$ case of this induction uses that the two paths agree at
  $(x_0,x_0)$.
\end{definition}

Unfolding the definition on a word gives
\[
  H_\mu[x_1,\dots,x_k]
  =[\mu(x_1,x_2),\dots,\mu(x_1,x_k)]\concat H_\mu[x_2,\dots,x_k]
  =\prod_{i<j}[\mu(x_i,x_j)],
\]
with the pairs in lexicographic order. James's map is the case where $Y$ is
the smash product $X\wedge X$, the cofibre of the inclusion
$X\vee X\to X\times X$ of the two axes, and $\mu$ is the quotient map
$(x,x')\mapsto x\wedge x'$. The cofibre provides exactly the data that $\mu$
needs: a path to the base point from each point of either axis, and the
agreement of the two paths at the point where the axes meet. The formula
above is then James's formula $\prod_{i<j}[x_i\wedge x_j]$.

\begin{remark}\label{rem:name}
  In the literature on classical homotopy theory, James's map is usually
  called the James--Hopf \emph{invariant}. The name is historical. Hopf~\cite{Hopf1931} associated with every map
  $f:\Sn 3\to\Sn 2$ an integer, the linking number of the preimages of two
  generic points, and showed that it depends only on the homotopy class of
  $f$. James's map induces, on homotopy groups, maps
  $\pi_k(\Sigma X)\to\pi_k(\Sigma(X\wedge X))$ that generalize Hopf's
  invariant. As James showed~\cite{James1957}, for $X=\Sn 1$ and $k=3$,
  this is a map $\pi_3(\Sn 2)\to\pi_3(\Sn 3)\cong\ZZ$ that agrees with
  Hopf's invariant up to sign. The map itself is not invariant under
  anything, so we call $H_\mu$ the James--Hopf \emph{map}. The analogue of
  Hopf's invariant in this paper is the map $\HI$ of \cref{sec:counting}.
\end{remark}

\subsection{The Abelianized Map}

To extract integers out of the previous construction, we need to abelianize
the setting. We now fix $X$ to be $\Sn 1$, and $\mu:\Sn 1\times\Sn 1\to\Sn 2$
to be the map that traces the loop $\sigma(y)$ along the first coordinate: for
$y:\Sn 1$,
\[
  \mu(\base,y)\coloneqq\north,\qquad
  \ap{\mu(-,y)}(\lloop)\coloneqq\sigma(y).
\]
It collapses both axes: $\mu(\base,y)\equiv\north$, and
$\mu(x,\base)=\north$ by circle induction on $x$, using
$\sigma(\base)=\refl$ over $\lloop$. At $(\base,\base)$ both paths are
$\refl$, so they agree. The induced map $\Sn 1\wedge\Sn 1\to\Sn 2$ is the equivalence
$\Sn 1\wedge\Sn 1\simeq\Sn 2$ of Brunerie~\cite[Prop.~4.2.1]{Brunerie2016}, and
Ljungstr\"om and M\"ortberg~\cite[\S6.3]{LM2024} use the same clauses.
By the definition of the cup product of Brunerie, Ljungstr\"om and M\"ortberg~\cite{BLM2022}, the map $\mu$ also
satisfies $\lvert\mu(x,y)\rvert=x\cupp y$ for $x,y:\Sn 1$, by circle
induction on $x$.

\begin{definition}\label{def:h}
  Let $\deg:\J(\Sn 2)\to\K 2$ add up the letters:
  \[
    \deg(\nil)\coloneqq0,\qquad
    \deg(y\cons w)\coloneqq\lvert y\rvert+\deg(w),\qquad
    \ap{\deg}(\unit_w)\coloneqq\lambda_{\deg(w)}^{-1},
  \]
  where $\lambda_z:0+z=z$ is the left unit law of $\K 2$. The
  \emph{abelianized James--Hopf map} is
  $h\coloneqq\deg\circ H_\mu:\J(\Sn 1)\to\K 2$.
\end{definition}

The $\unit$ clause type-checks because $\lvert\north\rvert\equiv0$. Under
$\enc$, the map $\deg$ is the map \agda{f7'} of Ljungstr\"om and M\"ortberg's
formalization in the cubical library~\cite{cubical}, up to the presentation of
$\K 2$. There, it is defined by transport in a family over $\Sigma\Sn 2$, not
by recursion on words.

\begin{proposition}\label{prop:h-word}
  For $x_1,\dots,x_k:\Sn 1$,
  \[
    h[x_1,\dots,x_k]=\sum_{1\le i<j\le k}x_i\cupp x_j.
  \]
\end{proposition}

\begin{proof}
  By the computation of $H_\mu$ on words in \cref{sec:james-hopf-def},
  $H_\mu[x_1,\dots,x_k]$ is the word $\prod_{i<j}[\mu(x_i,x_j)]$. The map $\deg$ sends a word to the sum of its truncated letters, so
  $h[x_1,\dots,x_k]$ is the sum of the $\lvert\mu(x_i,x_j)\rvert$, and
  $\lvert\mu(x_i,x_j)\rvert=x_i\cupp x_j$.
\end{proof}

\begin{remark}\label{rem:cartan}
  The same clauses define $\deg:\J(\Sn 1)\to\K 1$, which sends a word to the
  sum of its truncated letters. By \cref{prop:h-word} and the distributivity
  of $\cupp$ over $+$, $h$ satisfies a Cartan formula: for words $u$ and $v$,
  \[
    h(u\concat v)=h(u)+h(v)+\deg(u)\cupp\deg(v).
  \]
  For $u\coloneqq[x]$ with $x:\Sn 1$, since $h[x]=0$ and
  $\deg[x]=\lvert x\rvert$, this reads
  \[
    h(x\cons v)=x\cupp\deg(v)+h(v).
  \]
  The first term collects the pairs that contain the first letter, and the
  second term the others. In general, $h\circ\enc:\Omega\Sn 2\to\K 2$ does not send composition
  of loops to addition. This is why, in \cref{sec:counting}, we apply it only
  to tori that are trivial on both axes.
\end{remark}

\section{Commutators and Counting}
\label{sec:counting}

We now use $h$ to define a map $\HI:(\Sn 1*\Sn 1\ptdto\Sn 2)\to\ZZ$. To a pointed
map, it associates a torus $\T^2\to\Omega\Sn 2$ that is trivial on both axes; it
then applies $h\circ\enc$ pointwise and takes the class of the result in
$H^2(\T^2)\cong\ZZ$. We pass to homotopy classes of such maps only in
\cref{sec:brunerie}.

\subsection{Join Maps and Tori}

A \emph{torus} in a pointed type $X$ is a map $t:\T^2\to\Omega X$. For a torus $t$,
let $\bar t:\Sn 1*\Sn 1\ptdto X$ be the map defined by
\[
  \bar t(\inl(a))\coloneqq x_0,\qquad
  \bar t(\inr(b))\coloneqq x_0,\qquad
  \ap{\bar t}(\glue(a,b))\coloneqq t(a,b),
\]
pointed by $\refl$. We call a pointed map
$f:\Sn 1\ptdto(\Sn 1\ptdto\Omega X)$ a \emph{normalized torus}. Its underlying
function $t(a,b)\coloneqq f(a)(b)$ satisfies $t(a,\base)=\refl$ and
$t(\base,b)=\refl$, and we write $\bar f$ for $\bar t$. Equivalently, by the smash--hom adjunction, a normalized
torus is a pointed map $\Sn 1\wedge\Sn 1\ptdto\Omega X$, that is, a map
$\Sn 1\times\Sn 1\to\Omega X$ that collapses both axes in the sense of
\cref{sec:james-hopf-def}.

By~\cite[Lemma~6.1]{CBKB2024}, $f\mapsto\bar f$ is an equivalence
$(A\ptdto(B\ptdto\Omega X))\simeq(A*B\ptdto X)$ for all pointed $A$ and $B$.
By~\cite[arXiv version, proof of Lemma~6.1]{CBKB2024}, its inverse sends a
pointed map $g:\Sn 1*\Sn 1\ptdto X$ to the normalized torus $\hat g$ with
\[
  \hat g(a,b)\coloneqq g_0\cdot\ap g(\tau_{a,b})\cdot g_0^{-1},
\]
where
\[
  \tau_{a,b}\coloneqq\glue(\base,b)^{-1}\cdot\glue(a,b)\cdot\glue(a,\base)^{-1}\cdot\glue(\base,\base).
\]

A normalized torus can be built from its underlying function and two
homotopies, with no coherence between them. The type $\Omega X$ is
homogeneous, so, by~\cite[arXiv version, Lemma~B.12]{CBKB2024}, two pointed
maps $\Sn 1\ptdto\Omega X$ are equal as soon as their underlying maps are.
Hence, given a torus
$t:\T^2\to\Omega X$ with $t(a,\base)=\refl$ for all $a$ and
$t(\base,b)=\refl$ for all $b$, there is a normalized torus with underlying
function $t$. Ljungstr\"om and M\"ortberg's formalization uses the same argument
for $X=\Sigma\Sn 2$.

\begin{definition}[Normalization]\label{def:normalization}
  For a torus $t:\T^2\to\Omega X$, the map $\bar t$ is pointed by
  $\refl$, so $\hat{\bar t}$ is a normalized torus with underlying function
  \[
    t'(a,b)\coloneqq\ap{\bar t}(\tau_{a,b})=t(\base,b)^{-1}\cdot t(a,b)\cdot t(a,\base)^{-1}\cdot t(\base,\base).
  \]
  We call it the \emph{normalization} of $t$.
\end{definition}

Since the two constructions are inverse, $\bar t'=\bar t$ as pointed maps.

\subsection{The Commutator Representative}

Recall the Whitehead product~\cite[\S3.3]{Brunerie2016},~\cite[\S6]{CBKB2024}. The
map $W:A*B\to\Sigma A\vee\Sigma B$ sends $\inl(a)$ to $\inr(\north)$ and
$\inr(b)$ to $\inl(\north)$, with
$\ap W(\glue(a,b))\coloneqq\ap{\inl}(\sigma(a))\cdot\glue(\ast)^{-1}\cdot\ap{\inr}(\sigma(b))$.
For $\alpha:\Sigma A\ptdto X$ and $\beta:\Sigma B\ptdto X$, the Whitehead
product is $[\alpha,\beta]\coloneqq(\alpha\vee\beta)\circ W:A*B\ptdto X$. We
write $\id$ for the identity map of $\Sn 2$, pointed by $\refl$, and
$i_2\coloneqq\settrunc{\id}\in\pi_2(\Sn 2)$ for its class. The map $\id\vee\id$
is the fold map, which sends $\glue(\ast)$ to $\refl$. So
$[\id,\id]:\Sn 1*\Sn 1\ptdto\Sn 2$ is, up to unit laws, the map $\bar\rho$ with
\[
  \rho(a,b)\coloneqq\sigma(a)\cdot\sigma(b).
\]
Precomposing with the equivalences $\Sn{p+q+1}\simeq\Sn p*\Sn q$, the bracket
induces the Whitehead product on homotopy groups~\cite[Remark~6.4]{CBKB2024}. In
particular, $[i_2,i_2]\in\pi_3(\Sn 2)$ is the class of $[\id,\id]$ precomposed
with $\Sn 3\simeq\Sn 1*\Sn 1$. Brunerie's number is the image of $[i_2,i_2]$
under a group isomorphism $\pi_3(\Sn 2)\cong\ZZ$.

The torus $\rho$ is not trivial on the axes: $\rho(a,\base)=\sigma(a)$ and
$\rho(\base,b)=\sigma(b)$. So we normalize it.

\begin{definition}[Commutator torus]\label{def:commutator}
  Let $c$ be the normalization of $\rho$. Using $\sigma(\base)=\refl$ and the
  groupoid laws, its underlying function is
  \[
    c(a,b)=\sigma(b)^{-1}\cdot\sigma(a)\cdot\sigma(b)\cdot\sigma(a)^{-1}.
  \]
\end{definition}

The map $\bar c$ is the map $\psi_{\id}(\id)$ of~\cite[\S6]{CBKB2024}, up to
unit laws. The equality $\bar c=\bar\rho$ is the instance $\alpha=\beta=\id$ of the
equality $\psi_\beta(\alpha)=[\alpha,\beta]$ proved there.

\subsection{The James--Hopf Invariant}

Let $\chi:(\T^2\to\K 2)\to\ZZ$ send $F$ to the image of $\settrunc F$ under
the isomorphism $H^2(\T^2)\cong\ZZ$ constructed by Brunerie, Ljungstr\"om
and M\"ortberg~\cite{BLM2022}. For an expression $E$ in variables
$a,b:\Sn 1$, we write $\chi_{a,b}(E)$ for $\chi\bigl((a,b)\mapsto E\bigr)$.
Then
\begin{equation}\label{eq:chi-ba}
  \chi_{a,b}(b\cupp a)=1.
\end{equation}
In the formalization, \eqref{eq:chi-ba} holds by normalization. Replacing
$\chi$ by $-\chi$ would change all signs below.

\begin{lemma}\label{lem:chi}
  \leavevmode
  \begin{enumerate}
  \item $\chi(F+G)=\chi(F)+\chi(G)$, $\chi(-F)=-\chi(F)$ and $\chi(0)=0$,
    where $+$, $-$ and $0$ act pointwise.
  \item If $F$ factors through a map $\T^2\to\Sn 1$, that is,
    $F(a,b)=f(m(a,b))$ for some $m:\T^2\to\Sn 1$ and $f:\Sn 1\to\K 2$, then
    $\chi(F)=0$. In particular, $\chi(F)=0$ if $F(a,b)$ depends only on $a$,
    or only on $b$.
  \item If $F(a,b)=G(a,b)$ for all $a,b$, then $\chi(F)=\chi(G)$.
  \end{enumerate}
\end{lemma}

\begin{proof}
  The first item holds because the operations of $H^2(\T^2)$ are induced by the
  pointwise ones, and the isomorphism is a group homomorphism. For
  the second, the class of $F$ is the pullback of the class of $f$ along
  $m$, and $H^2(\Sn 1)=0$. The third holds by function extensionality.
\end{proof}

\begin{definition}[James--Hopf invariant]\label{def:HI}
  We define $\HI:(\Sn 1*\Sn 1\ptdto\Sn 2)\to\ZZ$ by
  \[
    \HI(g)\coloneqq\chi_{a,b}\bigl(h(\enc(\hat g(a,b)))\bigr).
  \]
\end{definition}

The map $h\circ\enc:\Omega\Sn 2\to\K 2$ is pointed, since $\enc(\refl)=\nil$
and $h(\nil)=0$. So $\HI$ is the composite
\begin{equation}\label{eq:HI-composite}
  (\Sn 1*\Sn 1\ptdto\Sn 2)
  \xrightarrow{g\mapsto\hat g}(\Sn 1\ptdto(\Sn 1\ptdto\Omega\Sn 2))
  \xrightarrow{(h\circ\enc)\circ-}(\Sn 1\ptdto(\Sn 1\ptdto\K 2))
  \xrightarrow{\ \chi\ }\ZZ.
\end{equation}

The normalization of a normalized torus $f$ is itself, so, if $t$ is its
underlying function,
\begin{equation}\label{eq:HI-torus}
  \HI(\bar f)=\chi_{a,b}\bigl(h(\enc(t(a,b)))\bigr).
\end{equation}
For an arbitrary torus $t:\T^2\to\Omega\Sn 2$ with normalization $f$,
we have $\HI(\bar t)=\HI(\bar f)$, which~\eqref{eq:HI-torus} computes.

\subsection{Counting Pairs}

A \emph{letter} is a map $\ell:\T^2\to\Sn 1$. We only need the letters
$\ell(a,b)=a^pb^q$ with $p,q\in\ZZ$, computed with the multiplication of $\Sn 1$, and we
call $(p,q)\in\ZZ^2$ the \emph{step} of such a letter.

\begin{lemma}\label{lem:pairs}
  For letters $\ell,\ell'$ with steps $(p,q)$ and $(r,s)$,
  \[
    \chi_{a,b}\bigl(\ell(a,b)\cupp\ell'(a,b)\bigr)
    =-\det\begin{pmatrix}p&r\\q&s\end{pmatrix}=qr-ps.
  \]
\end{lemma}

\begin{proof}
  Let $a,b:\Sn 1$. In $\K 1$, $\lvert a^pb^q\rvert=p\lvert a\rvert+q\lvert b\rvert$, because
  the addition is induced by the multiplication of $\Sn 1$ and
  $\lvert x^{-1}\rvert=-\lvert x\rvert$. By bilinearity of $\cupp$,
  \[
    \ell(a,b)\cupp\ell'(a,b)=pr\,(a\cupp a)+ps\,(a\cupp b)+qr\,(b\cupp a)+qs\,(b\cupp b).
  \]
  By \cref{lem:chi}, $\chi_{a,b}(a\cupp a)=\chi_{a,b}(b\cupp b)=0$, and
  $\chi_{a,b}(b\cupp a)=1$ by~\eqref{eq:chi-ba}. To compute $\chi_{a,b}(a\cupp b)$,
  consider the map $(a,b)\mapsto(a\cdot b)\cupp(a\cdot b)$. It factors
  through the multiplication $\T^2\to\Sn 1$, so $\chi$ sends it to $0$ by
  \cref{lem:chi}. By bilinearity it equals
  $(a\cupp a)+(a\cupp b)+(b\cupp a)+(b\cupp b)$. Hence
  $\chi_{a,b}(a\cupp b)=-\chi_{a,b}(b\cupp a)=-1$. Using \cref{lem:chi} once more, the
  total is $qr-ps$.
\end{proof}

\begin{theorem}[Area formula]\label{thm:area}
  Let $f$ be a normalized torus whose underlying function has the form
  $t(a,b)=\sigma(\ell_1(a,b))\cdot\ldots\cdot\sigma(\ell_k(a,b))$, with
  letters of steps $z_1,\dots,z_k$. Then
  \[
    \HI(\bar f)=-\sum_{i<j}\det(z_i,z_j)=-2\,\Area(z_1,\dots,z_k),
  \]
  where $\Area(z_1,\dots,z_k)$ is the signed area enclosed by the lattice
  path $0,\ z_1,\ z_1+z_2,\ \dots,\ z_1+\dots+z_k$, closed by a segment back
  to $0$.
\end{theorem}

\begin{proof}
  By~\eqref{eq:HI-torus}, \cref{lem:enc} and \cref{prop:h-word},
  $\HI(\bar f)=\chi_{a,b}\bigl(\sum_{i<j}\ell_i(a,b)\cupp\ell_j(a,b)\bigr)$,
  which is $-\sum_{i<j}\det(z_i,z_j)$ by \cref{lem:chi} and
  \cref{lem:pairs}. For the second equality, write
  $P_m\coloneqq z_1+\dots+z_m$. The shoelace formula gives
  \[
    2\Area(z_1,\dots,z_k)=\sum_{m=1}^k\det(P_{m-1},P_m)=\sum_{m=1}^k\det(P_{m-1},z_m)
    =\sum_{i<m}\det(z_i,z_m).\qedhere
  \]
\end{proof}

\begin{theorem}\label{thm:count}
  \leavevmode
  \begin{enumerate}
  \item For the commutator torus of \cref{def:commutator},
    $\HI(\bar c)=-2$.
  \item Let $\mathsf{hopf}:\Sn 1*\Sn 1\ptdto\Sn 2$ be the Hopf map, presented,
    following Ljungstr\"om and M\"ortberg~\cite{LM2023}, by
    $\ap{\mathsf{hopf}}(\glue(a,b))\coloneqq\sigma(a^{-1}\cdot b)$, constant
    $\north$ on $\inl$ and $\inr$. Then $\HI(\mathsf{hopf})=1$.
  \end{enumerate}
\end{theorem}

\begin{proof}
  (1) By \cref{cor:enc-word}, $\enc(c(a,b))=[b^{-1},a,b,a^{-1}]$. So,
  by~\eqref{eq:HI-torus} and \cref{prop:h-word},
  \begin{align*}
    \HI(\bar c)
    &=\chi_{a,b}\bigl(h[b^{-1},a,b,a^{-1}]\bigr)\\
    &=\chi_{a,b}\bigl(b^{-1}\cupp a+b^{-1}\cupp b+b^{-1}\cupp a^{-1}
      +a\cupp b+a\cupp a^{-1}+b\cupp a^{-1}\bigr).
  \end{align*}
  By \cref{lem:chi}, $\chi$ sends this sum to the sum of the values of its
  terms, which \cref{lem:pairs} gives:
  \begin{multline*}
    \underbrace{\chi_{a,b}(b^{-1}\cupp a)}_{-1}
    +\underbrace{\chi_{a,b}(b^{-1}\cupp b)}_{0}
    +\underbrace{\chi_{a,b}(b^{-1}\cupp a^{-1})}_{1}\\
    +\underbrace{\chi_{a,b}(a\cupp b)}_{-1}
    +\underbrace{\chi_{a,b}(a\cupp a^{-1})}_{0}
    +\underbrace{\chi_{a,b}(b\cupp a^{-1})}_{-1}
    =-2.
  \end{multline*}
  The lattice path, in blue in \cref{fig:lattice}, goes once counterclockwise
  around the unit square $[0,1]\times[-1,0]$, of area $1$.

  (2) We have $\mathsf{hopf}=\bar t$ for $t(a,b)\coloneqq\sigma(a^{-1}\cdot b)$.
  Using $\sigma(\base)=\refl$, its normalization (\cref{def:normalization}) is
  \[
    t'(a,b)=\sigma(b)^{-1}\cdot\sigma(a^{-1}\cdot b)\cdot\sigma(a^{-1})^{-1}.
  \]
  By \cref{cor:enc-word}, its word is $[b^{-1},a^{-1}b,a]$. So,
  by~\eqref{eq:HI-torus} and \cref{prop:h-word},
  \begin{align*}
    \HI(\mathsf{hopf})
    &=\chi_{a,b}\bigl(h[b^{-1},a^{-1}b,a]\bigr)\\
    &=\chi_{a,b}\bigl(b^{-1}\cupp a^{-1}b+b^{-1}\cupp a+a^{-1}b\cupp a\bigr),
  \end{align*}
  and, as in (1),
  \[
    \underbrace{\chi_{a,b}(b^{-1}\cupp a^{-1}b)}_{1}
    +\underbrace{\chi_{a,b}(b^{-1}\cupp a)}_{-1}
    +\underbrace{\chi_{a,b}(a^{-1}b\cupp a)}_{1}
    =1.
  \]
  The lattice path, in red in \cref{fig:lattice}, goes clockwise around a
  triangle of area $\frac12$.
\end{proof}

\begin{remark}\label{rem:normalized}
  Formula~\eqref{eq:HI-torus} applies only to normalized tori. The torus $\rho$
  also represents $[i_2,i_2]$, through $\bar\rho$, and applying $h\circ\enc$ to it
  pointwise gives the word $[a,b]$ and the value $\chi_{a,b}(a\cupp b)=-1$. This is not
  $\pm2$. Instead, $\HI(\bar\rho)=\HI(\bar c)=-2$, because $c$ is the
  normalization of $\rho$, and this is where the commutator form of the
  Whitehead product enters. The map $t\mapsto\HI(\bar t)$ is also not additive
  for the pointwise product of tori: for $t_1(a,b)\coloneqq\sigma(a)$ and
  $t_2(a,b)\coloneqq\sigma(b)$, the normalizations $t_1'$ and $t_2'$ are trivial,
  so $\HI(\bar t_1)=\HI(\bar t_2)=0$, while their product is $\rho$.
\end{remark}

\begin{remark}
  Suppose that a word has letters among $a^{\pm1}$ and $b^{\pm1}$ only, and
  that its lattice path is closed. Then the path runs along the grid lines,
  its signed area is an integer, and \cref{thm:area} gives an even value. An
  odd value requires a diagonal letter such as $a^{-1}b$, and therefore uses
  the multiplication of $\Sn 1$. In this sense, the factor $2$ in
  Brunerie's number is the ratio between the unit square traced by the
  commutator and the triangle traced by the Hopf map.
\end{remark}

\subsection{Brunerie's Number}
\label{sec:brunerie}

We now pass to homotopy classes. Since $\ZZ$ is a set, $\HI$ induces a map
$\settrunc{\HI}:\pi_3^*(\Sn 2)\to\ZZ$, with $\settrunc{\HI}(\settrunc g)=\HI(g)$.
We show that it is a group homomorphism by writing it as a composite of group
homomorphisms, namely the truncations of the maps in~\eqref{eq:HI-composite}.
Twice, we compare the product of a fundamental group with a pointwise
operation, using the following form of the Eckmann--Hilton argument.

\begin{lemma}[Eckmann--Hilton]\label{lem:EH}
  Let $(Y,e)$ be a pointed type with a binary operation $\oplus$ and paths
  $e\oplus y=y$ and $y\oplus e=y$ for $y:Y$ that agree at $y\coloneqq e$.
  For pointed maps $F,G:\Sn 1\ptdto(\Sn 1\ptdto Y)$, the product of $\settrunc F$ and
  $\settrunc G$ in $\pi_1(\Sn 1\ptdto Y)$ is the class of a pointed map whose
  underlying function is homotopic to $(a,b)\mapsto F(a,b)\oplus G(a,b)$.
\end{lemma}

\begin{proof}
  Let $M\coloneqq\Sn 1\to Y$, with the pointwise operation, still written
  $\oplus$, and with unit the constant map at $e$. Its unit laws are pointwise,
  so they also agree at the unit. Let $p$ and $q$ be the images in $M$ of the
  loops of $F$ and $G$, each conjugated by its pointing. The product of
  $\settrunc F$ and $\settrunc G$ is the class of the concatenation of these two
  loops, whose underlying function, viewed as a map $\Sn 1\to M$, is $q\cdot p$.

  First, the maps $a\mapsto p(a)\oplus q(a)$ and $q\cdot p$, from $\Sn 1$ to
  $M$, are homotopic. Indeed, $\ap{\oplus}(p,q)=(e\oplus q)\cdot(p\oplus e)$,
  and the unit laws turn the right-hand side into $q\cdot p$. Because the two
  unit laws agree at $e$, this takes a single square. Second, conjugating a loop
  by a path does not change it up to free homotopy, so $p$ and $q$ are homotopic
  to $a\mapsto F(a)$ and $a\mapsto G(a)$.
\end{proof}

We now turn to the first map in~\eqref{eq:HI-composite}:

\begin{proposition}\label{prop:bridge}
  For every pointed type $X$, $g\mapsto\hat g$ induces a group isomorphism
  \[
    \pi_3^*(X)\cong\pi_1(\Sn 1\ptdto\Omega X).
  \]
\end{proposition}

\begin{proof}
  Since $g\mapsto\hat g$ is an equivalence, it induces a bijection on set
  truncations. Both groups are sets, so it suffices to check additivity on
  classes. Both are also abelian, so the order of the factors does not matter.
  Ljungstr\"om and M\"ortberg~\cite{LM2023} define the product of $\settrunc g$
  and $\settrunc{g'}$ in $\pi_3^*(X)$ as the class of the join map of the
  pointwise product of $\hat g$ and $\hat{g'}$. This pointwise product is a
  normalized torus, so it is its own normalization, and it remains to show that
  it also represents the product of $\settrunc{\hat g}$ and $\settrunc{\hat{g'}}$
  in $\pi_1(\Sn 1\ptdto\Omega X)$.

  In $\Omega X$, the left and right unit laws of composition agree at $\refl$.
  So, by \cref{lem:EH} with $Y\coloneqq\Omega X$, this product is the class of a
  pointed map whose underlying function is homotopic to the pointwise product of
  $\hat g$ and $\hat{g'}$. Since $\Omega X$ and $\Sn 1\ptdto\Omega X$ are
  homogeneous, a normalized torus is determined by its underlying
  function~\cite[arXiv version, Lemma~B.12]{CBKB2024}, which concludes.
\end{proof}

For $X=\Sigma\Sn 2$, this isomorphism is part of Ljungstr\"om and M\"ortberg's
formalization in the cubical library~\cite{cubical}, as
\agda{π₁S¹→∙ΩS³'≅π₃*S³'}, where it is used to compute their Brunerie number.
Their proof uses no property of $\Sigma\Sn 2$. We formalize it for arbitrary $X$.

The second map in~\eqref{eq:HI-composite}, post-composition with the pointed
map $h\circ\enc$, is a pointed map
$(\Sn 1\ptdto\Omega\Sn 2)\ptdto(\Sn 1\ptdto\K 2)$, so it induces a group
homomorphism on $\pi_1$.

When it comes to the third map in~\eqref{eq:HI-composite}, $\chi$, its target
$\ZZ$ is a set, so it induces a map $\Xi:\pi_1(\Sn 1\ptdto\K 2)\to\ZZ$. For a
pointed map $F:\Sn 1\ptdto(\Sn 1\ptdto\K 2)$, we have
\[
  \Xi(\settrunc F)=\chi_{a,b}\bigl(F(a,b)\bigr).
\]

\begin{lemma}\label{lem:xi}
  The map $\Xi$ is a group homomorphism.
\end{lemma}

\begin{proof}
  Since $\ZZ$ is a set, additivity is a proposition, so we may check it on
  classes. In $\K 2$, the left and right unit laws of addition agree at $0$ by
  definition. So, for pointed maps $F,G$, \cref{lem:EH} with $Y\coloneqq\K 2$
  shows that the product of $\settrunc F$ and $\settrunc G$ is the class of a
  pointed map whose underlying function is homotopic to
  $(a,b)\mapsto F(a,b)+G(a,b)$. So $\Xi$ is additive by \cref{lem:chi}.
\end{proof}

\begin{proposition}\label{prop:HI-hom}
  The map
  \[
    \settrunc{\HI}:\pi_3^*(\Sn 2)\xrightarrow[\cong]{\text{\cref{prop:bridge}}}
    \pi_1(\Sn 1\ptdto\Omega\Sn 2)
    \xrightarrow{\pi_1((h\circ\enc)\circ-)}
    \pi_1(\Sn 1\ptdto\K 2)
    \xrightarrow{\ \Xi\ }\ZZ
  \]
  is a group homomorphism.
\end{proposition}

\begin{proof}
  By~\eqref{eq:HI-composite} and the functoriality of the set truncation,
  $\settrunc{\HI}$ is the displayed composite. Its three maps are group homomorphisms by
  \cref{prop:bridge}, by the functoriality of $\pi_1$ and by \cref{lem:xi}.
\end{proof}

\begin{theorem}\label{thm:main}
  \leavevmode
  \begin{enumerate}
  \item $\settrunc{\HI}:\pi_3^*(\Sn 2)\to\ZZ$ is a group isomorphism.
  \item For every group isomorphism $\varphi:\pi_3(\Sn 2)\cong\ZZ$,
    $\lvert\varphi([i_2,i_2])\rvert=2$.
  \item $\pi_4(\Sn 3)\cong\ZZ/2\ZZ$.
  \end{enumerate}
\end{theorem}

\begin{proof}
  (1) As shown by Brunerie~\cite{Brunerie2016} and by Ljungstr\"om and
  M\"ortberg~\cite{LM2023} using the Hopf fibration, the
  group $\pi_3^*(\Sn 2)\cong\pi_3(\Sn 2)$ is infinite cyclic. The map
  $\settrunc{\HI}$ is a homomorphism by \cref{prop:HI-hom}, and by
  \cref{thm:count} it has $1$ in its image. A homomorphism $\ZZ\to\ZZ$ with
  $1$ in its image is $\pm\id$, so $\settrunc{\HI}$ is an isomorphism.

  (2) Let $e:\pi_3(\Sn 2)\cong\pi_3^*(\Sn 2)$ be the isomorphism induced by
  $\Sn 3\simeq\Sn 1*\Sn 1$. It sends $[i_2,i_2]$ to the class of $[\id,\id]$, which
  is $\settrunc{\bar\rho}$, and hence $\settrunc{\bar c}$ since $\bar c=\bar\rho$.
  The map $\varphi\circ(\settrunc{\HI}\circ e)^{-1}$ is an automorphism of $\ZZ$,
  hence $\pm\id$. So $\varphi([i_2,i_2])=\pm\settrunc{\HI}(e[i_2,i_2])=\pm\HI(\bar c)$,
  which has absolute value $2$ by \cref{thm:count}.

  (3) By~\cite[Prop.~3.4.4]{Brunerie2016}, the map
  $\pi_3(\Sn 2)\to\pi_4(\Sn 3)$ induced by $\sigma$ is surjective, and its
  kernel is generated by $[i_2,i_2]$. Hence
  $\pi_4(\Sn 3)\cong\pi_3(\Sn 2)/\langle[i_2,i_2]\rangle$, which is
  $\ZZ/2\ZZ$ by (1) and (2).
\end{proof}

\section{Conclusion}
\label{sec:conclusion}

By introducing a univalent version of the James--Hopf map, a useful tool
from classical homotopy theory, we turned the computation of
Brunerie's number into a counting game. There are two key ingredients
in our approach: 1) the commutator form of $[i_2,i_2]$ that emerges
from~\cite[\S6]{CBKB2024} as a normalized torus, and 2) the
abelianized map $h$ that transforms words of $\J(\Sn 1)$ into sums of
cup products of two classes of degree one.

Combined, they offer a visual representation of $[i_2,i_2]$ as a lattice path
enclosing a unit square, and of the Hopf map as a lattice path enclosing half
of it (\cref{fig:lattice}). Brunerie's number is, up to the sign that encodes
the orientation of each path, the ratio between the two areas.

Most of the argument takes place before passing to homotopy classes: $\HI$ is
defined on pointed maps $\Sn 1*\Sn 1\ptdto\Sn 2$, and both values are computed
on explicit representatives. Homotopy classes enter only at the end, to show
that $\HI$ induces a group isomorphism $\pi_3^*(\Sn 2)\cong\ZZ$, through the
Eckmann--Hilton argument of \cref{lem:EH}. Besides the isomorphism
$\pi_3(\Sn 2)\cong\ZZ$ obtained from the Hopf fibration, the only cohomological
input is $H^2(\T^2)\cong\ZZ$, $H^2(\Sn 1)=0$ and the bilinearity of the cup
product of two classes of degree one.

We now compare our proof with the two earlier ones, describe its formalization
and list some directions for future work.

\paragraph*{Comparison}
\Cref{tab:comparison} compares the three proofs of $|n|=2$.

\begin{table}[t]
\caption{Three proofs of $|n|=2$.}
\label{tab:comparison}
\centering
\small
\begin{tabularx}{\linewidth}{@{}l*{3}{>{\centering\arraybackslash}X}@{}}
  \toprule
  & Brunerie~\cite{Brunerie2016}
  & Ljungstr\"om--M\"ortberg~\cite{LM2023}
  & this paper\\
  \midrule
  $\pi_3(\Sn 2)\cong\ZZ$ & Hopf fibration & Hopf fibration & Hopf fibration\\
  map to $\ZZ$ & cup product in a cofibre & lift through the Hopf fibration, then $\K 2$ & James--Hopf map, then $\K 2$\\
  value on $[i_2,i_2]$ & cohomology of $\J_2(\Sn 2)$ & explicit lifts & $6$ pairs\\
  value on the Hopf map & Gysin sequence & by construction & $3$ pairs\\
  \bottomrule
\end{tabularx}
\end{table}

As maps to $\ZZ$, ours and Ljungstr\"om and M\"ortberg's differ only in how they
leave $\pi_3^*(\Sn 2)$. Their formalized computation uses a homomorphism
\agda{computer}, the composite
\[
  \pi_3^*(\Sigma\Sn 2)\cong\pi_1(\Sn 1\ptdto\Omega\Sigma\Sn 2)
  \xrightarrow{\pi_1(\agda{f7'}\circ-)}\pi_1(\Sn 1\ptdto\K 2)\to\ZZ,
\]
which follows the pattern of \cref{prop:HI-hom} one sphere up. Let
$\tilde H:\Omega\Sn 2\to\Omega\Sigma\Sn 2$ be $H_\mu$ read through $\enc$ on both
sides. Since their \agda{f7'} is our $\deg$ read through $\enc$, we have
$h\circ\enc=\agda{f7'}\circ\tilde H$, up to the presentation of $\K 2$. The last
maps of the two composites agree: both are homomorphisms out of the infinite
cyclic group $\pi_1(\Sn 1\ptdto\K 2)$, and both send $(a,b)\mapsto b\cupp a$ to
$1$. So $\settrunc{\HI}$ can be construed as \agda{computer} precomposed with
the map $\pi_3^*(\Sn 2)\to\pi_3^*(\Sigma\Sn 2)$ that $\tilde H$ induces.
Ljungstr\"om and M\"ortberg obtain a map $\pi_3^*(\Sn 2)\to\pi_3^*(\Sigma\Sn 2)$
differently: they invert post-composition with the Hopf map, through an
explicit lift of the class of $\bar\rho$. Since
$\HI(\mathsf{hopf})=1$, the map induced by $\tilde H$ is that inverse. The
James--Hopf map thus gives this inverse by a formula on representatives: it
sends the class of $g:\Sn 1*\Sn 1\ptdto\Sn 2$ to the class of $\bar t$, with
$t(a,b)\coloneqq\tilde H(\hat g(a,b))$, whereas they lift a single class by hand.
We have not formalized this comparison.

Read through the lens of our work, Ljungstr\"om and M\"ortberg's amused
observation about the negative sign of their Brunerie
number~\cite[\S6.3]{LM2024} can be restated more seriously. By
\cref{thm:count,thm:main}, the class $\settrunc{[\id,\id]}$ in
$\pi_3^*(\Sn 2)$ is $-2\settrunc{\mathsf{hopf}}$. So, once the natural
generator of $\pi_3(\Sn 2)$ is chosen, the sign of Brunerie's number is forced.

\paragraph*{Formalization}
The proofs of \cref{thm:count,thm:main}, and everything they depend on, are
formalized in Cubical Agda~\cite{VMA2019} (Agda~2.8.0, cubical
library~0.9~\cite{cubical}), with the \texttt{-{}-safe} flag and no
postulates. This includes the James--Hopf map $H_\mu$ for an arbitrary map
$\mu$ that collapses both axes, the normalization of tori, and
\cref{lem:EH} for an arbitrary H-space whose unit laws agree. We formalize
\cref{lem:pairs} only for the pairs that occur in \cref{thm:count}, and we
formalize neither \cref{thm:area} in general, nor the remarks, nor the
comparison above. The formalization also proves the equality
$\settrunc{[\id,\id]}=-2\settrunc{\mathsf{hopf}}$ in $\pi_3^*(\Sn 2)$.

The development consists of eleven literate Agda modules, which follow the
structure of \cref{sec:james-hopf,sec:counting}, with about 1000 lines of
code. About 200 of them adapt Ljungstr\"om and M\"ortberg's proof of
\cref{prop:bridge} to an arbitrary target. To keep the comparison with their
code direct, we keep their own proof of additivity there, instead of
\cref{lem:EH}. The last step of \cref{thm:main} follows the template of their
\agda{BrunerieGroupEquiv}. The whole development type-checks in about six
seconds on a modern laptop. It is available at
\url{https://github.com/pierrecagne/james-hopf-agda}.
\Cref{tab:formal} lists the main correspondences.

\begin{table}[t]
\caption{Correspondence with the formalization.}
\label{tab:formal}
\centering
\small
\begin{tabular}{@{}ll@{}}
  \toprule
  Result & Agda name\\
  \midrule
  \Cref{lem:enc} & \agda{enc-refl}, \agda{enc-·}, \agda{enc-σ}\\
  \Cref{lem:inv-sigma,cor:enc-word} & \agda{inv-σ}, \agda{enc-σprod}\\
  \Cref{def:H} & \agda{H}, \agda{κ}\\
  \Cref{def:h} & \agda{μ}, \agda{μ-⌣}, \agda{deg}, \agda{h}\\
  \Cref{prop:h-word} & \agda{h-word}\\
  \Cref{def:normalization} & \agda{normalize}, \agda{normalize-formula}, \agda{bar-normalize},\\
  & \agda{hat-bar}, \agda{bar-hat}\\
  \Cref{def:commutator} & \agda{commutator-norm}, \agda{commutator-formula},\\
  & \agda{[id,id]≡\ensuremath{\bar\rho}}, \agda{commutator≡[id,id]}\\
  \Cref{lem:chi},~\eqref{eq:chi-ba} & \agda{χ-+}, \agda{χ-pullback}, \agda{χ-cong}, \agda{χ-ba}\\
  \Cref{def:HI},~\eqref{eq:HI-torus} & \agda{HI}, \agda{HI-torus}\\
  \Cref{lem:pairs}, for the pairs needed & \agda{χ-ab}, \agda{χ-b⁻a}, \dots\\
  \Cref{thm:count} & \agda{HI-commutator}, \agda{HI-hopf}\\
  \Cref{lem:EH} & \agda{EH-∙Π}\\
  \Cref{prop:bridge} & \agda{π₃*≅π₁Gr}\\
  \Cref{lem:xi} & \agda{Ξ}\\
  \Cref{prop:HI-hom} & \agda{HI-hom}, \agda{HI-hom-class}\\
  \Cref{thm:main} & \agda{HI-equiv}, \agda{η↦[id,id]}, \agda{brunerie}, \agda{π₄S³≅ℤ/2ℤ}\\
  $\settrunc{[\id,\id]}=-2\settrunc{\mathsf{hopf}}$ & \agda{[id,id]≡-2hopf}\\
  \bottomrule
\end{tabular}
\end{table}

Only one value is computed by normalization, namely~\eqref{eq:chi-ba}, which
takes well under a second. Larger terms do not normalize in reasonable time
with the library's $\K 2$ and $H^2(\T^2)\cong\ZZ$. Even the value
$\chi_{a,b}(a\cupp b)$ of a single pair does not normalize within five
minutes, and neither does a sum in $\K 2$ or a letter that contains a product
in $\Sn 1$, such as $a^{-1}b$. In the presentation of $\K 2$ that
Ljungstr\"om and M\"ortberg use for their computation, a sum of two cup
products normalizes within seconds, but a sum of three does not finish within
five minutes. The rest of the count is therefore proved with the laws of
\cref{lem:chi,lem:pairs}. The function $\chi$ is declared \texttt{opaque}.
Otherwise Agda unfolds the isomorphism $H^2(\T^2)\cong\ZZ$ whenever it
compares two values of $\chi$, and type-checking does not finish within
several minutes.

\paragraph*{Future Work}
\begin{itemize}
\item Formalize the area formula (\cref{thm:area}) for arbitrary words, and the
  comparison with Ljungstr\"om and M\"ortberg's \agda{computer}. The latter
  would give a formalized formula on representatives for the inverse of
  post-composition with the Hopf map.
\item Compute $\HI(\bar c)$ by normalization. It reduces to the class of an
  explicit map $\T^2\to\K 2$, much smaller than Brunerie's original definition,
  yet even a single pair does not normalize in reasonable time with the current
  library. Like Ljungstr\"om and M\"ortberg's simplified Brunerie
  numbers~\cite{LM2024}, it could serve as a benchmark for implementations of
  univalent type theories.
\item Extend the count to the Whitehead squares $[i_n,i_n]\in\pi_{2n-1}(\Sn n)$,
  where $i_n$ is the class of $\id_{\Sn n}$. Their classical Hopf invariant is
  $\pm2$ for even $n$ and $0$ for odd $n$. For $n>2$, the sphere $\Sn{n-1}$ is
  in general not an H-space, so the factors $\sigma(x)^{-1}$ need another treatment, and
  graded commutativity of the cup product, which we avoided, comes into play.
\item Study, as James~\cite{James1957} does classically, the fibre sequences
  that the James--Hopf map belongs to. For spheres, they include the EHP
  sequence.
\item Formalize the general equality $\psi_\beta(\alpha)=[\alpha,\beta]$
  of~\cite[\S6]{CBKB2024}, of which $\bar c=\bar\rho$ is an instance.
\end{itemize}

\bibliography{references}

\begin{thebibliography}{10}

\bibitem{Brunerie2016}
Guillaume Brunerie.
\newblock {\em On the homotopy groups of spheres in homotopy type theory}.
\newblock PhD thesis, Universit{\'e} Nice Sophia Antipolis, 2016.
\newblock arXiv:1606.05916.
\newblock \href {https://doi.org/10.70675/cf8a3cbdz983bz4459zba70za083071b67e1}
  {\path{doi:10.70675/cf8a3cbdz983bz4459zba70za083071b67e1}}.

\bibitem{Brunerie2019}
Guillaume Brunerie.
\newblock The {J}ames construction and $\pi_4(\mathbb{S}^3)$ in homotopy type
  theory.
\newblock {\em Journal of Automated Reasoning}, 63(2):255--284, 2019.
\newblock arXiv:1710.10307.
\newblock \href {https://doi.org/10.1007/s10817-018-9468-2}
  {\path{doi:10.1007/s10817-018-9468-2}}.

\bibitem{BLM2022}
Guillaume Brunerie, Axel Ljungstr{\"o}m, and Anders M{\"o}rtberg.
\newblock Synthetic integral cohomology in {C}ubical {A}gda.
\newblock In {\em 30th EACSL Annual Conference on Computer Science Logic (CSL
  2022)}, volume 216 of {\em LIPIcs}, pages 11:1--11:19, 2022.
\newblock \href {https://doi.org/10.4230/LIPIcs.CSL.2022.11}
  {\path{doi:10.4230/LIPIcs.CSL.2022.11}}.

\bibitem{CBKB2024}
Pierre Cagne, Ulrik Buchholtz, Nicolai Kraus, and Marc Bezem.
\newblock On symmetries of spheres in univalent foundations.
\newblock In {\em Proceedings of the 39th Annual ACM/IEEE Symposium on Logic in
  Computer Science (LICS 2024)}, pages 1--14, 2024.
\newblock arXiv:2401.15037.
\newblock \href {https://doi.org/10.1145/3661814.3662115}
  {\path{doi:10.1145/3661814.3662115}}.

\bibitem{DH2021}
Sanath~K. Devalapurkar and Peter~J. Haine.
\newblock On the {J}ames and {H}ilton--{M}ilnor splittings, and the metastable
  {EHP} sequence.
\newblock {\em Documenta Mathematica}, 26:1423--1464, 2021.
\newblock arXiv:1912.04130.
\newblock \href {https://doi.org/10.4171/DM/845} {\path{doi:10.4171/DM/845}}.

\bibitem{GrbicWu2006}
Jelena Grbi{\'c} and Jie Wu.
\newblock Applications of combinatorial groups to {H}opf invariant and the
  exponent problem.
\newblock {\em Algebraic \& Geometric Topology}, 6:2229--2255, 2006.
\newblock arXiv:math/0602204.
\newblock \href {https://doi.org/10.2140/agt.2006.6.2229}
  {\path{doi:10.2140/agt.2006.6.2229}}.

\bibitem{Hopf1931}
Heinz Hopf.
\newblock {\"U}ber die {A}bbildungen der dreidimensionalen {S}ph{\"a}re auf die
  {K}ugelfl{\"a}che.
\newblock {\em Mathematische Annalen}, 104:637--665, 1931.
\newblock \href {https://doi.org/10.1007/BF01457962}
  {\path{doi:10.1007/BF01457962}}.

\bibitem{Jack2023}
Tom Jack.
\newblock $\pi_4\mathbb{S}^3\not\cong1$ and another {B}runerie number in
  {CCHM}.
\newblock Extended abstract, Second International Conference on Homotopy Type
  Theory (HoTT 2023), 2023.
\newblock Code: \url{https://github.com/pi3js2/pi4s3}.
\newblock URL:
  \url{https://hott.github.io/HoTT-2023/abstracts/HoTT-2023_abstract_21.pdf}.

\bibitem{James1955}
Ioan~Mackenzie James.
\newblock Reduced product spaces.
\newblock {\em Annals of Mathematics}, 62(1):170--197, 1955.
\newblock \href {https://doi.org/10.2307/2007107} {\path{doi:10.2307/2007107}}.

\bibitem{James1957}
Ioan~Mackenzie James.
\newblock On the suspension sequence.
\newblock {\em Annals of Mathematics}, 65(1):74--107, 1957.
\newblock \href {https://doi.org/10.2307/1969666} {\path{doi:10.2307/1969666}}.

\bibitem{LM2023}
Axel Ljungstr{\"o}m and Anders M{\"o}rtberg.
\newblock Formalizing $\pi_4(\mathbb{S}^3)\cong\mathbb{Z}/2\mathbb{Z}$ and
  computing a {B}runerie number in {C}ubical {A}gda.
\newblock In {\em 38th Annual ACM/IEEE Symposium on Logic in Computer Science
  (LICS 2023)}, pages 1--13, 2023.
\newblock \href {https://doi.org/10.1109/LICS56636.2023.10175833}
  {\path{doi:10.1109/LICS56636.2023.10175833}}.

\bibitem{LM2024}
Axel Ljungstr{\"o}m and Anders M{\"o}rtberg.
\newblock Formalising and computing the fourth homotopy group of the $3$-sphere
  in {C}ubical {A}gda, 2024.
\newblock Extended version of their LICS 2023 paper, arXiv:2302.00151v3.
\newblock \href {https://doi.org/10.48550/arXiv.2302.00151}
  {\path{doi:10.48550/arXiv.2302.00151}}.

\bibitem{cubical}
{The Agda Community}.
\newblock Cubical {A}gda library, version 0.9, 2025.
\newblock URL: \url{https://github.com/agda/cubical/releases/tag/v0.9}.

\bibitem{HoTTBook}
{The Univalent Foundations Program}.
\newblock {\em Homotopy Type Theory: Univalent Foundations of Mathematics}.
\newblock Institute for Advanced Study, Princeton, 2013.
\newblock URL: \url{https://homotopytypetheory.org/book}.

\bibitem{VMA2019}
Andrea Vezzosi, Anders M{\"o}rtberg, and Andreas Abel.
\newblock Cubical {A}gda: a dependently typed programming language with
  univalence and higher inductive types.
\newblock {\em Proceedings of the ACM on Programming Languages},
  3(ICFP):87:1--87:29, 2019.
\newblock \href {https://doi.org/10.1145/3341691} {\path{doi:10.1145/3341691}}.

\end{thebibliography}

\end{document}